\documentclass[12pt]{article}
\usepackage{amsmath, amsthm, amssymb,enumitem}
\usepackage[top=1cm,left=1.5cm,right=1cm,bottom=1.5cm]{geometry}
\usepackage{booktabs}

\theoremstyle{plain}
\usepackage[table]{xcolor}
\newtheorem{theorem}{Theorem}
\newtheorem{definition}[theorem]{Definition}
\newtheorem{lemma}[theorem]{Lemma}

\newtheorem{conjecture}[theorem]{Conjecture}
\newtheorem{corollary}[theorem]{Corollary}

\usepackage{array,color,colortbl}

\definecolor{col0}{HTML}{17365D}
\definecolor{col1}{HTML}{0072B2}
\definecolor{col2}{HTML}{E69F00}
\definecolor{col3}{HTML}{009E73}
\definecolor{col4}{HTML}{CC29A7}
\definecolor{col5}{HTML}{C7C9A7}
\definecolor{col6}{HTML}{FF0000}
\definecolor{col7}{HTML}{00FF00}

\def\eref#1{$(\ref{#1})$}
\def\sref#1{\S$\ref{#1}$}
\def\lref#1{Lemma~$\ref{#1}$}
\def\dref#1{Definition~$\ref{#1}$}
\def\tref#1{Theorem~$\ref{#1}$}
\def\Tref#1{Table~$\ref{#1}$}

\def\cref#1{Conjecture~$\ref{#1}$}
\def\Cref#1{Corollary~$\ref{#1}$}

\renewcommand{\geq}{\geqslant}
\renewcommand{\leq}{\leqslant}
\renewcommand{\ge}{\geqslant}
\renewcommand{\le}{\leqslant}
\renewcommand{\emptyset}{\varnothing}
\def\Z{\mathbb{Z}}

\def\X{\mathcal{X}}
\def\={\equiv}

\def\dfrac#1#2{\lower0.15ex\hbox{\large$\frac{#1}{#2}$}}

\makeatletter
\g@addto@macro\bfseries{\boldmath}
\makeatother

\title{Partitions of Latin squares into symmetric $2$-plexes} 

\author{
Nicholas J. Cavenagh\thanks{
Department of Mathematics,
 The University of Waikato,
 Private Bag 3105,
 Hamilton 3240, New Zealand.}\\
\texttt{nickc@waikato.ac.nz}\\ 
\and
Ian M. Wanless
\thanks{
School of Mathematics, Monash University, Clayton 3800, Australia.}\\ 
\texttt{ian.wanless@monash.edu}\\
}

\begin{document}

\date{}
\maketitle

\begin{abstract}
A $k$-plex is a partial Latin square that intersects each row, column
and symbol exactly $k$ times.  We show that a partition
of a unipotent symmetric Latin square of order $2n$ into symmetric
$2$-plexes is equivalent to an $n\times (2n-1)$ balanced tournament 
design. We further show that relaxing the unipotent condition gives an
equivalence to a type of extended balanced tournament design.

With this motivation, we consider which abelian groups of even order
have a Cayley table that partitions into symmetric $2$-plexes.  We
show there is no such partition for elementary abelian $2$-groups of
order $2^m\geq 4$. We conjecture that there are only three other abelian
groups of even order with no partition: $\Z_4$, $\Z_6$ and $\Z_8$.
We also show that if there exists a skew starter in $\Z_n$, then there
exists a partition of the Cayley table of $\Z_{2n}$ into symmetric 2-plexes.
We show that there is a skew starter in $\Z_{5p}$ for every
prime $p>3$ satisfying $p\equiv3\bmod4$.
\end{abstract}



\section{Introduction}

We index the rows and columns of an $n\times n$ array $L$ by a set
$N(n)$ of size $n$, with $L_{i,j}$ denoting the \emph{symbol} in cell
$(i,j)$. We sometimes consider an array~$L$ to be a set of ordered
triples $L=\{(i,j,L_{i,j})\}$, called \emph{entries}, so that the
notion of a subset of an array is precise.  
A \emph{partial Latin square} (PLS) of \emph{order} $n$ is an $n\times n$
array in which some cells may be empty, the set of possible symbols 
$N(n)$ has size $n$, and each symbol occurs at most once in each row
and column.  A \emph{Latin square} is a PLS with no empty cells.
In a Latin square $L$ of order $n$, a \emph{$k$-plex} is a subset of
$L$ consisting of $kn$ entries in which each row, column and symbol is
represented exactly $k$ times.  We call such a PLS a $k$-plex of order
$n$.  
A \emph{transversal} of a Latin square is a $1$-plex. 

In this paper we consider partitions of Latin squares into plexes.
Such problems have proved important over more than two centuries; see
\cite{transurvey} for a survey.  The most celebrated theorem in the
area was conjectured by Hall and Paige, and proved by Evans, Wilcox
and Bray \cite{BCCSZ,evans,wilcox}:

\begin{theorem}\label{t:HP}
The Cayley table of a group $G$ has a partition into transversals
$(1$-plexes$)$ if and only if the Sylow $2$-subgroups of $G$ are trivial
or non-cyclic.
\end{theorem}

A (partial) Latin square $P$ of order $n$ is said to be
\emph{symmetric} if it is invariant under transpose; that
is $$P^T:=\{(j,i,P_{i,j}):(i,j,P_{i,j})\in P \}=P.$$ This paper
considers the problem of decomposing a Latin square into symmetric
$2$-plexes. An example, using the Cayley table of $\Z_{12}$ and with
colours indicating the six $2$-plexes, is
\begin{equation}\label{e:Z12}
  \begin{array}{cccccccccccc}
\cellcolor{col1}0&\cellcolor{col4}1&\cellcolor{col4}2&\cellcolor{col2}3&\cellcolor{col1}4&\cellcolor{col6}5&\cellcolor{col2}6&\cellcolor{col6}7&\cellcolor{col3}8&\cellcolor{col3}9&\cellcolor{col5}10&\cellcolor{col5}11\\
\cellcolor{col4}1&\cellcolor{col2}2&\cellcolor{col6}3&\cellcolor{col2}4&\cellcolor{col1}5&\cellcolor{col5}6&\cellcolor{col3}7&\cellcolor{col4}8&\cellcolor{col6}9&\cellcolor{col1}10&\cellcolor{col3}11&\cellcolor{col5}0\\
\cellcolor{col4}2&\cellcolor{col6}3&\cellcolor{col3}4&\cellcolor{col5}5&\cellcolor{col3}6&\cellcolor{col1}7&\cellcolor{col6}8&\cellcolor{col5}9&\cellcolor{col2}10&\cellcolor{col1}11&\cellcolor{col4}0&\cellcolor{col2}1\\
\cellcolor{col2}3&\cellcolor{col2}4&\cellcolor{col5}5&\cellcolor{col4}6&\cellcolor{col5}7&\cellcolor{col1}8&\cellcolor{col4}9&\cellcolor{col3}10&\cellcolor{col6}11&\cellcolor{col6}0&\cellcolor{col3}1&\cellcolor{col1}2\\
\cellcolor{col1}4&\cellcolor{col1}5&\cellcolor{col3}6&\cellcolor{col5}7&\cellcolor{col5}8&\cellcolor{col2}9&\cellcolor{col4}10&\cellcolor{col4}11&\cellcolor{col2}0&\cellcolor{col6}1&\cellcolor{col6}2&\cellcolor{col3}3\\
\cellcolor{col6}5&\cellcolor{col5}6&\cellcolor{col1}7&\cellcolor{col1}8&\cellcolor{col2}9&\cellcolor{col6}10&\cellcolor{col2}11&\cellcolor{col3}0&\cellcolor{col5}1&\cellcolor{col3}2&\cellcolor{col4}3&\cellcolor{col4}4\\
\cellcolor{col2}6&\cellcolor{col3}7&\cellcolor{col6}8&\cellcolor{col4}9&\cellcolor{col4}10&\cellcolor{col2}11&\cellcolor{col1}0&\cellcolor{col1}1&\cellcolor{col5}2&\cellcolor{col5}3&\cellcolor{col6}4&\cellcolor{col3}5\\
\cellcolor{col6}7&\cellcolor{col4}8&\cellcolor{col5}9&\cellcolor{col3}10&\cellcolor{col4}11&\cellcolor{col3}0&\cellcolor{col1}1&\cellcolor{col2}2&\cellcolor{col1}3&\cellcolor{col5}4&\cellcolor{col2}5&\cellcolor{col6}6\\
\cellcolor{col3}8&\cellcolor{col6}9&\cellcolor{col2}10&\cellcolor{col6}11&\cellcolor{col2}0&\cellcolor{col5}1&\cellcolor{col5}2&\cellcolor{col1}3&\cellcolor{col3}4&\cellcolor{col4}5&\cellcolor{col1}6&\cellcolor{col4}7\\
\cellcolor{col3}9&\cellcolor{col1}10&\cellcolor{col1}11&\cellcolor{col6}0&\cellcolor{col6}1&\cellcolor{col3}2&\cellcolor{col5}3&\cellcolor{col5}4&\cellcolor{col4}5&\cellcolor{col4}6&\cellcolor{col2}7&\cellcolor{col2}8\\
\cellcolor{col5}10&\cellcolor{col3}11&\cellcolor{col4}0&\cellcolor{col3}1&\cellcolor{col6}2&\cellcolor{col4}3&\cellcolor{col6}4&\cellcolor{col2}5&\cellcolor{col1}6&\cellcolor{col2}7&\cellcolor{col5}8&\cellcolor{col1}9\\
\cellcolor{col5}11&\cellcolor{col5}0&\cellcolor{col2}1&\cellcolor{col1}2&\cellcolor{col3}3&\cellcolor{col4}4&\cellcolor{col3}5&\cellcolor{col6}6&\cellcolor{col4}7&\cellcolor{col2}8&\cellcolor{col1}9&\cellcolor{col6}10\\
\end{array}
\end{equation}
A motivation for considering this problem comes from connections  
between partitions of a symmetric Latin square into symmetric $2$-plexes and 
balanced tournament designs, described in \sref{s:BTD}. Note
that any Latin square that decomposes into symmetric $2$-plexes must
itself be symmetric. 
Hence, in \sref{s:abelgrp} when we are pursuing 
an analogue of \tref{t:HP} for our problem, we can restrict attention
to abelian groups. 
 
To this end, given a group $G$ with operation $\circ$, let $L(G)$ be
the Latin square which is the Cayley table for $G$. Specifically,
index the rows, columns and symbols by $G$ and let $L(G)_{i,j}=i\circ j$
for each $i,j\in G$. We make the following conjecture. 

\begin{conjecture}\label{cj:abelgrpcase}
For abelian groups $G$ of even order, the Latin square $L(G)$ has a
partition into symmetric $2$-plexes unless $G$ is 
elementary abelian (other than $\Z_2$) or $G\in\{\Z_4,\Z_6,\Z_8\}$.
\end{conjecture}

It has been conjectured \cite{Wan02} that every Latin square of even
order has a partition into $2$-plexes. Data on the number of such
partitions in Latin squares of small order can be found in
\cite{EW11}. We are not aware of any previous work imposing symmetry
on the $2$-plexes in a partition.

Our progress towards \cref{cj:abelgrpcase} is summarised in the
conclusion (\sref{s:conc}).  In \tref{t:useskew} we show that the
existence of a skew starter in a cyclic group of odd order $n$ implies
that $L(\Z_{2n})$ has a partition into symmetric $2$-plexes. However,
the existence spectrum for skew starters has not been completely
settled. In \sref{s:skew} we review what was known and give
constructions of skew starters for some of the previously unsolved
cases. In \sref{s:structcyc} we prove some structural results about
cycles in symmetric $2$-plexes, which are then used in
\sref{s:abelgrp}.

\section{Symmetric $2$-plex partitions and balanced tournament designs}\label{s:BTD}

The utility of tournaments in the design of statistical experiments has long
been known \cite{Dav59,GJ05}.
A \emph{balanced tournament design} (BTD) of order $n$ is the
arrangement of all pairs from a set of size $2n$ into an $n\times
(2n-1)$ array such that each element appears once in every column and
no element appears more than twice in any row. See, for example, Table
\ref{tab:BTD}.

\begin{table}[h!]
\centering
\begin{tabular}{|c|c|c|c|c|c|c|}
\hline
\{7,8\}&\{3,6\}&\{5,6\}&
\{2,4\}&\{3,5\}&\{1,2\}&\{1,4\}\\
\hline
\cellcolor{col3}\{1,6\}&
\cellcolor{col3}\{2,8\}&
\cellcolor{col3}\{1,3\}&
\cellcolor{col3}\{3,7\}&
\cellcolor{col3}\{4,7\}&
\cellcolor{col3}\{4,6\}&
\cellcolor{col3}\{5,8\}\\
\hline
\cellcolor{col1}\{2,5\}&
\cellcolor{col1}\{1,7\}&
\cellcolor{col1}\{4,8\}&
\cellcolor{col1}\{1,5\}&\cellcolor{col1}\{2,6\}&
\cellcolor{col1}\{3,8\}&
\cellcolor{col1}\{6,7\}\\
\hline
\cellcolor{col2}\{3,4\}
\cellcolor{col2}&
\cellcolor{col2}\{4,5\}&\cellcolor{col2}\{2,7\}&
\cellcolor{col2}\{6,8\}&
\cellcolor{col2}\{1,8\}&
\cellcolor{col2}\{5,7\}&\cellcolor{col2}\{2,3\}\\
\hline
\end{tabular}
\caption{\label{tab:BTD}A BTD of order $4$.}
\end{table}

A Latin square is said to be \emph{unipotent} if every symbol on the
main diagonal is the same.
In a symmetric Latin square of order $n$, observe that each
symbol appears an even (odd) number of times on the main diagonal if
$n$ is even (respectively, odd).  It follows that if a Latin
square of order $n$ is symmetric and unipotent, then $n$ is even.

\begin{theorem}
A {\rm BTD} of order $n$ is equivalent to a partition of a unipotent
symmetric Latin square of order $2n$ into symmetric $2$-plexes.
\end{theorem}

\begin{proof}
  Index the columns of the BTD of order $n$ with $\{1,2,\dots,2n-1\}$
  and index the rows with $\{1,2,\dots,n\}$.
	
We construct a Latin square $L$ of order $2n$ (where
$N(2n)=\{1,2,\dots,2n\}$) with a partition $P_1$, $P_2,\dots,P_n$ into
symmetric $2$-plexes as follows.  For each pair $\{x,y\}$ that occurs
in row $i$ and column $j$ of the BTD, let $L_{x,y}=L_{y,x}=j$, adding
these entries to $P_i$.  From \cite{LV89} (or an elementary counting
argument), for each $k\in\{1,2,\dots,2n\}$ there is a unique row
$i\in\{1,2,\dots,n\}$ of the BTD not containing $k$ twice; let
$L_{k,k}=2n$, in turn adding this entry to $P_i$.
	
This process is clearly reversible. 
\end{proof}

\begin{table}[h!]
  \centering
  \begin{tabular}{|c|c|c|c|c|c|c|c|}
  \hline
\cellcolor{col2}8&6&
\cellcolor{col3}3&7&
\cellcolor{col1}4&
\cellcolor{col3}1&
\cellcolor{col1}2&\cellcolor{col2}5\\
\hline
6&
\cellcolor{col3}8&
\cellcolor{col2}7&4&
\cellcolor{col1}1&
\cellcolor{col1}5&
\cellcolor{col2}3&
\cellcolor{col3}2\\
\hline
\cellcolor{col3}3&
\cellcolor{col2}7&
\cellcolor{col1}8&
\cellcolor{col2}1&5&2&

\cellcolor{col3}4&
\cellcolor{col1}6\\
\hline
7&4&
\cellcolor{col2}1&
\cellcolor{col1}8&
\cellcolor{col2}2&
\cellcolor{col3}6&
\cellcolor{col3}5
&
\cellcolor{col1}3\\
\hline
\cellcolor{col1}4&
\cellcolor{col1}1&5&
\cellcolor{col2}2&
\cellcolor{col3}8&3&
\cellcolor{col2}6&
\cellcolor{col3}7\\
\hline
\cellcolor{col3}1&
\cellcolor{col1}5&2&
\cellcolor{col3}6&3&
\cellcolor{col2}8&
\cellcolor{col1}7&
\cellcolor{col2}4\\
\hline
\cellcolor{col1}2&\cellcolor{col2}3&
\cellcolor{col3}4&
\cellcolor{col3}5&
\cellcolor{col2}6&
\cellcolor{col1}7&8&1\\
\hline
\cellcolor{col2}5&
\cellcolor{col3}2&
\cellcolor{col1}6&
\cellcolor{col1}3&
\cellcolor{col3}7&\cellcolor{col2}4&1&8\\
\hline
\end{tabular}
\caption{\label{table:1.6}A $2$-plex partition of a Latin square corresponding to \Tref{tab:BTD}.}
\end{table}

An \emph{extended} BTD or XBTD of order $n$ is an $n\times 2n$ array
based on a set $S$ of size $2n$ such that: (1)~each cell contains an
unordered pair from $S$; (2)~each element appears twice per row;
(3)~each element occurs once per column; (4)~every element is paired
with each other element at least once in the array and exactly twice
with precisely one other element.  Effectively, there is a partition
${\mathcal P}$ of $S$ into pairs such that each pair from ${\mathcal
  P}$ occurs twice in the array and every other pair from $S$ occurs
exactly once.  We call the pairs in ${\mathcal P}$ the \emph{extra
pairs}.  It is clear that if we take any BTD and create an extra
column from the deficient pairs in each row, we obtain an extended BTD
(hence the name).  However, if we delete a column from an XBTD we do
not always create a BTD, since the extra pairs may be spread across
many different columns.

\begin{table}[h!]
  \centering
\begin{tabular}{|c|c|c|c|c|c|c|c|}
\hline
\{7,8\}&
\{3,6\}&
\{5,6\}&
\{2,4\}&\{3,5\}&\{1,2\}&\{1,4\}&{\bf\{7,8\}}\\
\hline
\cellcolor{col3}\{1,6\}&
\cellcolor{col3}\{2,8\}&\cellcolor{col3}\{1,3\}&\cellcolor{col3}\{3,7\}&\cellcolor{col3}\{4,7\}&\cellcolor{col3}\{4,6\}&\cellcolor{col3}\{5,8\}&\cellcolor{col3}\{2,5\}\\
\hline
\cellcolor{col1}{\bf\{2,5\}}&
\cellcolor{col1}\{1,7\}&
\cellcolor{col1}\{4,8\}&
\cellcolor{col1}\{1,5\}&
\cellcolor{col1}\{2,6\}&
\cellcolor{col1}\{3,8\}&\cellcolor{col1}\{6,7\}&\cellcolor{col1}\{3,4\}\\
\hline
\cellcolor{col2}{\bf\{3,4\}}&
\cellcolor{col2}\{4,5\}&
\cellcolor{col2}\{2,7\}&
\cellcolor{col2}\{6,8\}&
\cellcolor{col2}\{1,8\}&
\cellcolor{col2}\{5,7\}&\cellcolor{col2}\{2,3\}&\cellcolor{col2}{\bf\{1,6\}}
\\
\hline
\end{tabular}
\caption{\label{table:two}An XBTD of order $4$ formed by adding
  a column to \Tref{tab:BTD}.}
\end{table}

\begin{table}[h!]
  \centering
  \begin{tabular}{|c|c|c|c|c|c|c|c|}
    \hline
\cellcolor{col2}8&6&
\cellcolor{col3}3&7&
\cellcolor{col1}4&
\cellcolor{col3}1&
\cellcolor{col1}2&
\cellcolor{col2}5\\
\hline
6&
\cellcolor{col1}1&
\cellcolor{col2}7&4&
\cellcolor{col3}8&
\cellcolor{col1}5&
\cellcolor{col2}3&
\cellcolor{col3}2\\
\hline
\cellcolor{col3}3&
\cellcolor{col2}7&
\cellcolor{col2}1&
\cellcolor{col1}8&5&2&
\cellcolor{col3}4&
\cellcolor{col1}6\\
\hline
7&4&
\cellcolor{col1}8&
\cellcolor{col2}1&
\cellcolor{col2}2&
\cellcolor{col3}6&
\cellcolor{col3}5
&\cellcolor{col1}3\\
\hline
\cellcolor{col1}4&
\cellcolor{col3}8&5&
\cellcolor{col2}2&
\cellcolor{col1}1&3&
\cellcolor{col2}6&
\cellcolor{col3}7\\
\hline
\cellcolor{col3}1&
\cellcolor{col1}5&2&
\cellcolor{col3}6&3&
\cellcolor{col2}8&
\cellcolor{col1}7&
\cellcolor{col2}4\\
\hline
\cellcolor{col1}2&
\cellcolor{col2}3&
\cellcolor{col3}4&
\cellcolor{col3}5&
\cellcolor{col2}6&
\cellcolor{col1}7&8&1\\
\hline
\cellcolor{col2}5&
\cellcolor{col3}2&
\cellcolor{col1}6&
\cellcolor{col1}3&
\cellcolor{col3}7&
\cellcolor{col2}4&1&8\\
\hline
\end{tabular}
\caption{\label{table:four}The symmetric $2$-plex partition of the Latin square corresponding to \Tref{table:two}.}
\end{table}

If an XBTD has the extra condition that no pair is repeated in a row
it is a \emph{stadium balanced array}; see \cite{dWER} and
\cite{LamkenStadium}. Note that \Tref{table:two} is an example of
an XBTD which is not a stadium balanced array, since the pair $\{7,8\}$ is
repeated in a row.

\begin{theorem}
  An {\rm XBTD} of order $n$, together with a set $\X$ of $n$
  identified positions which contain each of the extra pairs exactly
  once, is equivalent to a partition of a symmetric Latin square into
  symmetric $2$-plexes.
\end{theorem}

\begin{proof}
  Index the columns of the XBTD of order $n$ with $\{1,2,\dots,2n\}$
  and index the rows with $\{1,2,\dots,n\}$.

  We construct a symmetric Latin square $L$ of order $2n$ (where
  $N(2n)=\{1,2,\dots,2n\}$) with a partition $P_1$, $P_2,\dots,P_n$
  into symmetric $2$-plexes as follows.  Consider a pair $\{x,y\}$
  that occurs in row $i$ and column $j$ of the XBTD. If $(i,j)\not\in\X$,
  we let $L_{x,y}=L_{y,x}=j$ and add these entries to $P_i$.  If
  $(i,j)\in\X$, we let $L_{x,x}=L_{y,y}=j$, and add these entries to $P_i$.
  Treating every cell of the XBTD in this way, we construct our desired
  $L$, and again the construction is reversible.
\end{proof} 
 
The partition in \Tref{table:four} is constructed using the XBTD from
\Tref{table:two} with the set $\X$ marked in {\bf bold}.

\section{Skew starters}\label{s:skew}

Skew starters are useful for constructing a wide variety of designs
and codes \cite{CGZ,CRC,WM}.
In this section we review and extend known constructions for skew starters,
in preparation for deploying skew starters for our primary purpose of finding
decompositions of Cayley tables into symmetric 2-plexes.

Let $G$ be an abelian group of odd order $n$ with additive identity $0$.
A \emph{starter} for $G$ is a set $S$ of unordered pairs
$$S=\big\{\{s_i,t_i\} : 1\leq i\leq (n-1)/2\big\}$$
such that the union of these pairs is $G\setminus \{0\}$ 
and 
$$\{s_i-t_i,t_i-s_i:1\leq i\leq (n-1)/2\}=G\setminus \{0\}.$$
 A starter for $G$ is said to be \emph{skew} if:
 \begin{itemize} 
 \item for all $i$ such that 
 $1\leq i\leq (n-1)/2$, 
 $s_i+t_i\neq 0$; and
 \item for all
  $i,j$ such that
 $1\leq i<j\leq (n-1)/2$,   
 $s_i+t_i\not\in \{s_j+t_j,-(s_j+t_j)\}.$
\end{itemize}

For example, $\{\{2,3\},\{4,6\},\{1,5\}\}$ is a skew starter in the
abelian group $\Z_7$. Indeed, $n=7$ is known to be the smallest
integer for which there exists a skew starter in $\Z_n$.

We now present the main existence results for skew starters in the
literature, starting with two results from \cite{CGZ}. 

\begin{theorem} 
Suppose that $n$ is coprime to $6$ and either $n$ is coprime to $5$
or $n$ is divisible by $25$. Then there is a skew starter in $\Z_n$.
\end{theorem}

\begin{lemma}\label{l:prodconst}
There exists a skew starter in $\Z_n$ for 
$n\in\{35,55,65,85,95\}$.
If there exist skew starters in $\Z_n$
and $\Z_m$, then there exists a skew starter in $\Z_{nm}$.
\end{lemma}

Conversely, the following was shown by Wallis and Mullin \cite{WM}:

\begin{theorem}\label{t:noskew}
If $G$ is an abelian group of order $n\equiv 3\bmod{6}$ in which the
Sylow $3$-subgroups are cyclic, then there is no skew starter in $G$.
\end{theorem}

A corollary is that there is no skew starter in $\Z_n$ whenever $n$ is
divisible by $3$. This reduces the impact of there being no
skew starter in $\Z_3$, because no multiples of $3$ work. In contrast,
the fact that there is no skew starter in $\Z_5$ leaves an
inconvenient hole for recursive constructions. We patch half of this
hole now.

\begin{theorem}\label{t:skew5p}
  There exists a skew starter in $\Z_{5p}$ for every prime
  $p>3$ satisfying $p\=3\bmod4$.
\end{theorem}

\begin{proof}
  Since \lref{l:prodconst} gives a skew starter in $\Z_{5p}$ whenever
  $p\in\{7,11,19\}$, we will assume that $p\ge23$. We identify
  $\Z_{5p}$ with $\Z_5\times\Z_p$ using the Chinese remainder
  theorem and will write elements as pairs $(u,v)$ where $v$
  might be rational, but should always be taken modulo $p$.

Let $Q$ and $N$ be, respectively, the non-zero squares and non-squares
of $\mathbb{Z}_p$. Note that $-1\in N$ because $p\=3\bmod4$.
A \emph{section} is a set $\{u\}\times Q$ or
$\{u\}\times N$ with $u\in\mathbb{Z}_5$.
We split into cases depending on the value of $p\bmod24$.

{
    
  \begin{enumerate}[label=\textbf{Case \arabic{enumi}: },wide=0pt, leftmargin=0pt]
  
\item{$p\equiv 7\bmod{24}$}

Here $2\in Q$ and $3\in N$.

We start with a provisional map on sections as follows.
\begin{equation}\label{e:tab7mod24}
  \begin{tabular}{ccccc}\toprule
source  &  $(r_1,r_2)$ & image & sums & differences\\\midrule
$\{1\}\times Q$ & $(4,2)$ & $\{4\}\times Q$ & $\{0\}\times N$ & $\{2\}\times N$\\[1pt]
$\{2\}\times Q$ & $(3,-2)$ &  $\{1\}\times N$ & $\{3\}\times N$ & $\{1\}\times N$\\[1pt]
$\{2\}\times N$ & $(0,3)$ & $\{0\}\times Q$ & $\{2\}\times N$ & $\{2\}\times Q$\\[1pt]
$\{3\}\times N$ & $(1,-2)$ & $\{3\}\times Q$ & $\{1\}\times Q$ & $\{0\}\times Q$\\
$\{4\}\times N$ & $(0,-3)$ & $\{0\}\times N$ & $\{4\}\times Q$ & $\{4\}\times N$\\
\bottomrule\end{tabular}
\end{equation}
The interpretation of this table is that each element $(x,y)$ in the
source section gets paired with the element $(r_1x,r_2y)$ in the image
section to form a set $P_1$ of pairs. The last two columns in
\eref{e:tab7mod24} show the section that contains $(x,y)+(r_1x,r_2y)$ and
$(x,y)-(r_1x,r_2y)$, respectively.

In a secondary step, we adjust a fixed number of the pairs from this
provisional allocation. To do this we define the following patch $P_2$
consisting of 23 pairs:
\begin{center}
  \begin{tabular}{lllll}\toprule
$\{(0,3),\,(0,\tfrac{3}{2})\}$ & $\{(0,6),\,(0,-3)\}$ & $\{(1,1),\,(4,-\tfrac{1}{2})\}$&
$\{(1,2),\,(1,-4)\}$ & $\{(0,-1),\,(1,3)\}$\\[1pt]
$\{(1,6),\,(4,3)\}$ & $\{(1,-\tfrac{1}{6}),\,(3,-\tfrac{1}{2})\}$ & $\{(0,-\tfrac{3}{2}),\,(1,-\tfrac{3}{2})\}$&
$\{(0,9),\,(1,-3)\}$ & $\{(2,2),\,(3,4)\}$\\[1pt]
$\{(2,3),\,(2,-\tfrac{3}{2})\}$ & $\{(0,\tfrac{1}{2}),\,(2,-\tfrac{1}{2})\}$ & $\{(2,\tfrac{1}{6}),\,(4,\tfrac{1}{3})\}$&
$\{(2,-3),\,(4,-1)\}$ & $\{(2,-1),\,(4,0)\}$\\[1pt]
$\{(3,1),\,(4,-\tfrac{1}{3})\}$ & $\{(3,3),\,(4,-6)\}$ & $\{(3,\tfrac{3}{2}),\,(4,-3)\}$&
$\{(3,-6),\,(4,2)\}$ & $\{(0,-9),\,(3,-3)\}$\\[1pt]
$\{(3,-2),\,(4,4)\}$ & $\{(2,0),\,(4,-2)\}$ & $\{(1,0),\,(3,0)\}$\\
    \bottomrule\end{tabular}
\end{center}
Let $E$ be the set of elements of $\Z_5\times\Z_p$ that occur within any of the
pairs in our patch. Our skew starter then consists of
\[
P_2\cup\{w\in P_1:w\cap E=\emptyset\}.
\]
It remains to justify our construction. We start by explaining
how to check that all required sums are covered.
By inspection, the entries in the ``sums'' column
in \eref{e:tab7mod24} together with their
negatives cover all sums in $\Z_5\times(\Z_p\setminus\{0\})$. The purpose
of the patch is to pick up the sums $(\pm1,0)$ and $(\pm2,0)$, which are
achieved by the pairs $\{(1,0),(3,0)\}$ and $\{(0,1/2),(2,-1/2)\}$,
respectively. However, including these pairs in the patch means we lose
other pairs from $P_1$ which intersect these two. An example is the pair
$\{(2,-1/2),(0,-3/2)\}\in P_1$ which has sum $(2,-2)$. This sum is then
picked up again when we put $\{(1,2),(1,-4)\}$ in the patch. It is routine,
if somewhat laborious, to check that the sums
that are lost when we throw away pairs from $P_1$
are regained in this way by some pair in $P_2$. In symbols, we mean
\[
\big\{{\pm}(x+y):\{x,y\}\in P_1\text{ and }E\cap\{x,y\}\neq\emptyset\big\}
=\big\{{\pm}(x+y):\{x,y\}\in P_2\big\}\setminus\big\{(\pm1,0),(\pm2,0)\big\}.
\]
There is one other technicality that needs to be addressed, which is
that elements that look different might actually coincide. For
example, consider the pairs $\{(0,3),(0,3/2)\}$ and $\{(2,2),(3,4)\}$.
These pairs have respective sums $(0,9/2)$ and $(0,6)$, which in
$\Z_7$ are equal up to sign. For this reason, our construction fails
when $p=7$ (but that is not a problem, since we are assuming
$p\ge23$). The problem arises because $9/2\=-6$ implies that $21\=0$
and $21$ is divisible by $7$. There are many similar identities that
need to be checked to validate our construction, but none involve
any prime factor $p$ satisfying $7<p\=7\bmod24$.

This completes the description of how to check that our starter
covers all required sums. The
check that all required differences are covered can be performed in
exactly the same way. A similar check confirms that all non-zero
elements of $\Z_5\times\Z_p$ appear in the starter, and hence we
do indeed have a skew starter for this case.

The construction of the starter in each of the other cases will follow this
same template. Hence we will simply state the construction for those cases.

\item{$p\equiv 11\bmod{24}$}

Here $2\in N$ and $3\in Q$. We use this provisional map:
\begin{center}\begin{tabular}{ccccc}\toprule
source  &  $(r_1,r_2)$ & image & sums & differences\\\midrule
$\{1\}\times N$ & $(2,-2)$ & $\{2\}\times N$ & $\{3\}\times Q$ & $\{4\}\times N$\\
$\{2\}\times Q$ & $(0,-3)$ & $\{0\}\times N$ & $\{2\}\times Q$ & $\{2\}\times Q$\\
$\{3\}\times Q$ & $(1,2)$ & $\{3\}\times N$ & $\{1\}\times Q$ & $\{0\}\times N$\\
$\{4\}\times Q$ & $(4,-2)$ & $\{1\}\times Q$ & $\{0\}\times N$ & $\{3\}\times Q$\\
$\{4\}\times N$ & $(0,\tfrac{1}{2})$ & $\{0\}\times Q$ & $\{4\}\times Q$ & $\{4\}\times Q$\\
\bottomrule\end{tabular}\end{center}
with this patch consisting of 55 pairs:
\begin{center}\small\begin{tabular}{lllll}\toprule
$\{(0,\tfrac{1}{9}),\,(0,-\tfrac{1}{18})\}$ & $\{(0,-2),\,(0,-1)\}$ & $\{(0,-\tfrac{1}{2}),\,(1,1)\}$&
$\{(1,2),\,(3,-1)\}$ & $\{(1,3),\,(4,-1)\}$\\[1pt]
$\{(1,4),\,(3,-2)\}$ & $\{(1,\tfrac{1}{18}),\,(1,\tfrac{1}{9})\}$ & $\{(1,\tfrac{1}{6}),\,(2,\tfrac{1}{3})\}$&
$\{(1,-\tfrac{2}{3}),\,(3,-\tfrac{4}{3})\}$ & $\{(1,\tfrac{1}{3}),\,(4,-\tfrac{2}{3})\}$\\[1pt]
$\{(1,\tfrac{4}{3}),\,(1,\tfrac{2}{3})\}$ & $\{(1,-\tfrac{1}{2}),\,(2,-1)\}$ & $\{(0,-\tfrac{1}{6}),\,(1,\tfrac{1}{2})\}$&
$\{(0,3),\,(1,\tfrac{3}{2})\}$ & $\{(1,-\tfrac{1}{3}),\,(3,\tfrac{1}{6})\}$\\[1pt]
$\{(1,-\tfrac{1}{4}),\,(3,-\tfrac{1}{2})\}$ & $\{(1,-\tfrac{1}{6}),\,(4,-\tfrac{1}{3})\}$ & $\{(1,-\tfrac{1}{9}),\,(2,-\tfrac{2}{9})\}$&
$\{(1,0),\,(1,-\tfrac{1}{12})\}$ & $\{(0,-3),\,(1,-6)\}$\\[1pt]
$\{(0,\tfrac{3}{2}),\,(1,-3)\}$ & $\{(1,-2),\,(3,-4)\}$ & $\{(2,1),\,(2,-\tfrac{1}{2})\}$&
$\{(2,6),\,(4,-3)\}$ & $\{(2,\tfrac{1}{12}),\,(3,-\tfrac{1}{6})\}$\\[1pt]
$\{(2,\tfrac{1}{9}),\,(2,\tfrac{2}{9})\}$ & $\{(2,\tfrac{1}{6}),\,(3,\tfrac{1}{12})\}$ & $\{(2,0),\,(2,\tfrac{1}{4})\}$&
$\{(2,-\tfrac{3}{2}),\,(4,3)\}$ & $\{(2,\tfrac{1}{2}),\,(3,1)\}$\\[1pt]
$\{(2,-\tfrac{4}{3}),\,(3,\tfrac{2}{3})\}$ & $\{(0,-\tfrac{1}{3}),\,(2,-\tfrac{1}{3})\}$ & $\{(2,\tfrac{2}{3}),\,(3,\tfrac{1}{3})\}$&
$\{(2,-\tfrac{1}{6}),\,(4,\tfrac{1}{6})\}$ & $\{(2,-\tfrac{1}{9}),\,(3,-\tfrac{1}{18})\}$\\[1pt]
$\{(2,-4),\,(4,-2)\}$ & $\{(2,-3),\,(4,-\tfrac{3}{2})\}$ & $\{(3,2),\,(4,-4)\}$&
$\{(3,\tfrac{1}{9}),\,(4,-\tfrac{1}{18})\}$ & $\{(0,-\tfrac{2}{3}),\,(3,\tfrac{2}{9})\}$\\[1pt]
$\{(0,-\tfrac{3}{4}),\,(3,\tfrac{1}{4})\}$ & $\{(0,\tfrac{2}{3}),\,(3,-\tfrac{2}{3})\}$ & $\{(0,\tfrac{9}{2}),\,(3,-\tfrac{3}{2})\}$&
$\{(0,-\tfrac{1}{4}),\,(3,\tfrac{1}{2})\}$ & $\{(3,-\tfrac{1}{3}),\,(4,0)\}$\\[1pt]
$\{(0,\tfrac{1}{3}),\,(3,-\tfrac{1}{9})\}$ & $\{(3,-3),\,(4,6)\}$ & $\{(3,0),\,(4,1)\}$&
$\{(0,\tfrac{1}{12}),\,(4,\tfrac{1}{12})\}$ & $\{(4,\tfrac{2}{9}),\,(4,-\tfrac{1}{9})\}$\\[1pt]
$\{(0,\tfrac{1}{2}),\,(4,\tfrac{1}{4})\}$ & $\{(4,\tfrac{1}{3}),\,(4,-\tfrac{1}{6})\}$ & $\{(0,\tfrac{1}{4}),\,(4,-\tfrac{1}{2})\}$&
$\{(0,-\tfrac{3}{2}),\,(4,\tfrac{1}{2})\}$ & $\{(4,-\tfrac{4}{3}),\,(4,\tfrac{2}{3})\}$\\
\bottomrule\end{tabular}\end{center}

\item{$p\equiv 19\bmod{24}$, $p\ne 163$}

Here $2\in N$ and $3\in N$. We use this provisional map:
\begin{center}\begin{tabular}{ccccc}\toprule
source  &  $(r_1,r_2)$ & image & sums & differences\\\midrule
$\{1\}\times Q$ & $(0,-\tfrac{1}{2})$ & $\{0\}\times Q$ & $\{1\}\times N$ & $\{1\}\times Q$\\
$\{1\}\times N$ & $(3,3)$ & $\{3\}\times Q$ & $\{4\}\times N$ & $\{3\}\times N$\\
$\{2\}\times Q$ & $(0,2)$ & $\{0\}\times N$ & $\{2\}\times N$ & $\{2\}\times N$\\
$\{3\}\times N$ & $(4,-3)$ & $\{2\}\times N$ & $\{0\}\times N$ & $\{1\}\times N$\\
$\{4\}\times N$ & $(1,3)$ & $\{4\}\times Q$ & $\{3\}\times N$ & $\{0\}\times N$\\[1pt]
\bottomrule\end{tabular}\end{center}
with this patch consisting of $64$ pairs:
\begin{center}\small\begin{tabular}{lllll}\toprule
$\{(0,1),\,(0,\tfrac{1}{3})\}$ & $\{(0,-\tfrac{1}{18}),\,(0,\tfrac{1}{6})\}$ & $\{(0,-3),\,(0,-1)\}$&
$\{(1,2),\,(1,\tfrac{2}{3})\}$ & $\{(1,3),\,(2,-\tfrac{3}{2})\}$\\[1pt]
$\{(1,4),\,(3,-2)\}$ & $\{(1,6),\,(1,-2)\}$ & $\{(1,-\tfrac{1}{6}),\,(4,\tfrac{1}{3})\}$&
$\{(1,\tfrac{1}{9}),\,(4,\tfrac{2}{9})\}$ & $\{(1,-\tfrac{4}{3}),\,(1,-4)\}$\\[1pt]
$\{(1,-\tfrac{1}{3}),\,(4,-\tfrac{1}{6})\}$ & $\{(1,\tfrac{1}{12}),\,(2,\tfrac{1}{4})\}$ & $\{(1,-\tfrac{3}{2}),\,(2,\tfrac{3}{4})\}$&
$\{(1,-\tfrac{1}{2}),\,(3,-\tfrac{3}{2})\}$ & $\{(1,\tfrac{1}{2}),\,(3,-\tfrac{1}{6})\}$\\[1pt]
$\{(1,\tfrac{3}{2}),\,(4,\tfrac{1}{2})\}$ & $\{(1,-\tfrac{2}{9}),\,(1,-\tfrac{2}{3})\}$ & $\{(0,\tfrac{1}{9}),\,(1,\tfrac{1}{3})\}$&
$\{(1,\tfrac{4}{3}),\,(2,\tfrac{2}{3})\}$ & $\{(1,-\tfrac{1}{4}),\,(3,\tfrac{1}{2})\}$\\[1pt]
$\{(1,-\tfrac{1}{9}),\,(3,\tfrac{1}{18})\}$ & $\{(1,-18),\,(2,-6)\}$ & $\{(1,-3),\,(2,-9)\}$&
$\{(2,1),\,(4,-2)\}$ & $\{(2,2),\,(4,\tfrac{2}{3})\}$\\[1pt]
$\{(2,3),\,(2,6)\}$ & $\{(0,12),\,(2,4)\}$ & $\{(2,-\tfrac{1}{6}),\,(2,-\tfrac{1}{2})\}$&
$\{(2,\tfrac{1}{9}),\,(3,-\tfrac{1}{3})\}$ & $\{(2,-\tfrac{3}{4}),\,(4,-\tfrac{3}{4})\}$\\[1pt]
$\{(1,0),\,(2,-\tfrac{1}{3})\}$ & $\{(2,\tfrac{1}{2}),\,(4,\tfrac{1}{4})\}$ & $\{(2,\tfrac{9}{2}),\,(3,\tfrac{3}{2})\}$&
$\{(2,\tfrac{1}{3}),\,(3,\tfrac{1}{3})\}$ & $\{(2,-\tfrac{1}{4}),\,(4,\tfrac{1}{12})\}$\\[1pt]
$\{(0,\tfrac{1}{2}),\,(2,\tfrac{1}{6})\}$ & $\{(2,-3),\,(3,6)\}$ & $\{(2,-2),\,(4,-6)\}$&
$\{(2,-1),\,(4,-\tfrac{1}{3})\}$ & $\{(3,1),\,(3,2)\}$\\[1pt]
$\{(3,3),\,(4,-1)\}$ & $\{(0,8),\,(3,4)\}$ & $\{(3,9),\,(4,-18)\}$&
$\{(3,-\tfrac{3}{4}),\,(4,-\tfrac{3}{2})\}$ & $\{(3,\tfrac{1}{4}),\,(3,\tfrac{1}{12})\}$\\[1pt]
$\{(0,-\tfrac{3}{2}),\,(3,-\tfrac{9}{2})\}$ & $\{(0,\tfrac{3}{2}),\,(3,-\tfrac{1}{2})\}$ & $\{(0,2),\,(3,-\tfrac{2}{3})\}$&
$\{(0,\tfrac{1}{4}),\,(3,-\tfrac{1}{4})\}$ & $\{(0,-\tfrac{1}{3}),\,(3,-\tfrac{1}{9})\}$\\[1pt]
$\{(0,-6),\,(3,-12)\}$ & $\{(2,0),\,(3,-1)\}$ & $\{(3,0),\,(4,1)\}$&
$\{(0,9),\,(4,3)\}$ & $\{(0,\tfrac{4}{3}),\,(4,4)\}$\\[1pt]
$\{(4,9),\,(4,-3)\}$ & $\{(4,-\tfrac{9}{2}),\,(4,\tfrac{3}{2})\}$ & $\{(4,0),\,(4,-\tfrac{1}{2})\}$&
$\{(0,\tfrac{2}{3}),\,(4,-\tfrac{2}{3})\}$ & $\{(0,-\tfrac{2}{3}),\,(4,\tfrac{4}{3})\}$\\[1pt]
$\{(0,-\tfrac{3}{4}),\,(4,-\tfrac{1}{4})\}$ & $\{(0,\tfrac{2}{9}),\,(4,-\tfrac{1}{9})\}$ & $\{(0,-4),\,(4,-12)\}$&
$\{(0,-2),\,(4,-4)\}$\\
\bottomrule\end{tabular}\end{center}

Note that we have needed to exclude $p=163$ from this case because of
coincidences such as the following:
The patch contains pairs $\{(1,-1/9),(3,1/18)\}$ and
$\{(2,3),(2,6)\}$ with sums $(4,-1/18)$ and $(4,9)$,
respectively. But $-1/18\=9\bmod163$. The case $p=163$ will be handled
separately below.

\item{$p\equiv 23\bmod{24}$}

Here $2\in Q$ and $3\in Q$.  We use this provisional map:
\begin{center}\begin{tabular}{ccccc}\toprule
source  &  $(r_1,r_2)$ & image & sums & differences\\\midrule
$\{1\}\times Q$ & $(2,-3)$ & $\{2\}\times N$ & $\{3\}\times N$ & $\{4\}\times Q$\\
$\{2\}\times Q$ & $(0,-2)$ & $\{0\}\times N$ & $\{2\}\times N$ & $\{2\}\times Q$\\
$\{3\}\times N$ & $(1,-3)$ & $\{3\}\times Q$ & $\{1\}\times Q$ & $\{0\}\times N$\\
$\{4\}\times Q$ & $(0,2)$ & $\{0\}\times Q$ & $\{4\}\times Q$ & $\{4\}\times N$\\
$\{4\}\times N$ & $(4,3)$ & $\{1\}\times N$ & $\{0\}\times N$ & $\{3\}\times Q$\\
\bottomrule\end{tabular}\end{center}
with this patch consisting of $21$ pairs:
\begin{center}\small\begin{tabular}{lllll}\toprule
$\{(0,-\tfrac{2}{3}),\,(0,-2)\}$ & $\{(1,1),\,(3,0)\}$ & $\{(1,\tfrac{1}{6}),\,(2,\tfrac{1}{3})\}$&
$\{(1,\tfrac{1}{3}),\,(4,1)\}$ & $\{(1,-\tfrac{3}{2}),\,(1,\tfrac{1}{2})\}$\\[1pt]
$\{(0,-1),\,(1,-\tfrac{1}{2})\}$ & $\{(0,2),\,(1,-2)\}$ & $\{(1,-1),\,(4,\tfrac{1}{3})\}$&
$\{(0,1),\,(2,1)\}$ & $\{(2,\tfrac{1}{6}),\,(2,-\tfrac{1}{2})\}$\\[1pt]
$\{(2,-\tfrac{3}{2}),\,(3,-\tfrac{1}{2})\}$ & $\{(2,\tfrac{1}{2}),\,(4,\tfrac{1}{6})\}$ & $\{(2,-3),\,(4,0)\}$&
$\{(2,-1),\,(4,\tfrac{1}{2})\}$ & $\{(3,1),\,(4,-\tfrac{1}{3})\}$\\[1pt]
$\{(3,\tfrac{1}{2}),\,(4,-\tfrac{1}{6})\}$ & $\{(3,\tfrac{3}{2}),\,(4,-\tfrac{1}{2})\}$ & $\{(0,\tfrac{2}{3}),\,(3,-\tfrac{1}{3})\}$&
$\{(0,\tfrac{1}{3}),\,(3,-\tfrac{1}{6})\}$ & $\{(0,-\tfrac{1}{3}),\,(4,-\tfrac{2}{3})\}$\\[1pt]
$\{(1,0),\,(2,0)\}$\\
\bottomrule\end{tabular}\end{center}

\item{$p=163$}

Here $2\in N$ and $3\in N$. We use this provisional map:
\begin{center}\begin{tabular}{ccccc}\toprule
source  &  $(r_1,r_2)$ & image & sums & differences\\\midrule
$\{1\}\times Q$ & $(0,-3)$ & $\{0\}\times Q$ & $\{1\}\times Q$ & $\{1\}\times Q$\\
$\{1\}\times N$ & $(3,2)$ & $\{3\}\times Q$ & $\{4\}\times Q$ & $\{3\}\times Q$\\
$\{2\}\times Q$ & $(0,3)$ & $\{0\}\times N$ & $\{2\}\times Q$ & $\{2\}\times Q$\\
$\{3\}\times N$ & $(4,-3)$ & $\{2\}\times N$ & $\{0\}\times N$ & $\{1\}\times N$\\
$\{4\}\times Q$ & $(1,3)$ & $\{4\}\times N$ & $\{3\}\times Q$ & $\{0\}\times Q$\\
\bottomrule\end{tabular}\end{center}
with this patch consisting of $44$ pairs:
\begin{center}\small\begin{tabular}{lllll}\toprule
$\{(0,3),\,(0,-9)\}$ & $\{(0,-\tfrac{1}{2}),\,(0,\tfrac{3}{2})\}$ & $\{(1,1),\,(4,\tfrac{1}{3})\}$&
$\{(1,2),\,(1,6)\}$ & $\{(1,3),\,(3,3)\}$\\[1pt]
$\{(0,-3),\,(1,9)\}$ & $\{(1,-\tfrac{1}{6}),\,(1,-\tfrac{1}{2})\}$ & $\{(0,\tfrac{1}{9}),\,(1,-\tfrac{1}{3})\}$&
$\{(1,0),\,(1,\tfrac{2}{3})\}$ & $\{(1,\tfrac{1}{3}),\,(1,\tfrac{1}{9})\}$\\[1pt]
$\{(0,9),\,(1,\tfrac{1}{6})\}$ & $\{(1,-3),\,(4,-9)\}$ & $\{(1,-2),\,(2,\tfrac{2}{3})\}$&
$\{(0,-\tfrac{1}{3}),\,(1,-1)\}$ & $\{(2,1),\,(3,-\tfrac{1}{3})\}$\\[1pt]
$\{(2,2),\,(3,0)\}$ & $\{(2,3),\,(2,9)\}$ & $\{(2,6),\,(3,-2)\}$&
$\{(2,-\tfrac{1}{9}),\,(3,\tfrac{1}{3})\}$ & $\{(2,-\tfrac{1}{6}),\,(3,\tfrac{1}{2})\}$\\[1pt]
$\{(0,-\tfrac{1}{9}),\,(2,-\tfrac{1}{3})\}$ & $\{(2,-\tfrac{3}{2}),\,(4,\tfrac{1}{2})\}$ & $\{(2,\tfrac{1}{2}),\,(4,-\tfrac{1}{2})\}$&
$\{(2,\tfrac{1}{3}),\,(4,\tfrac{1}{6})\}$ & $\{(0,-\tfrac{1}{6}),\,(2,\tfrac{1}{6})\}$\\[1pt]
$\{(0,-6),\,(2,\tfrac{1}{9})\}$ & $\{(2,-9),\,(3,-\tfrac{1}{6})\}$ & $\{(2,-6),\,(4,-3)\}$&
$\{(0,-1),\,(2,-3)\}$ & $\{(2,-2),\,(2,-1)\}$\\[1pt]
$\{(0,6),\,(3,2)\}$ & $\{(3,4),\,(4,0)\}$ & $\{(3,6),\,(4,\tfrac{1}{9})\}$&
$\{(3,-\tfrac{1}{9}),\,(4,6)\}$ & $\{(3,\tfrac{2}{3}),\,(4,-2)\}$\\[1pt]
$\{(0,-2),\,(3,-\tfrac{2}{3})\}$ & $\{(0,\tfrac{1}{6}),\,(3,-9)\}$ & $\{(3,-6),\,(4,-\tfrac{1}{9})\}$&
$\{(3,-1),\,(4,3)\}$ & $\{(0,1),\,(4,1)\}$\\[1pt]
$\{(2,0),\,(4,-\tfrac{1}{3})\}$ & $\{(0,\tfrac{1}{2}),\,(4,-\tfrac{3}{2})\}$ & $\{(0,2),\,(4,-6)\}$&
$\{(0,\tfrac{1}{3}),\,(4,-1)\}$\\
\bottomrule\end{tabular}\end{center}

\end{enumerate}

}

We have now given a construction for all required primes $p\=3\bmod4$.
\end{proof}

Our attempts to find skew starters in $\Z_{5p}$ for all primes
$p\=1\bmod4$ by similar methods failed, but we did find explicit skew
starters for many cases, including all primes $p<100$.
These can be found at \cite{WWWW}.
We now summarise what is known about the existence of skew starters
in light of our new results:

\begin{theorem}\label{t:skewsummary}
  For there to be a skew starter in $\Z_n$ we must have $n>5$ and
  $n$ coprime to $6$. If $n$ satisfies those necessary conditions
  then there is a skew starter in $\Z_n$ except possibly when
  $n=5m$ and $m$ is a product of primes, all of which are
  $1$ mod $4$ and greater than $100$.
\end{theorem}

\section{The structure of cycles in symmetric $2$-plexes}\label{s:structcyc}

Motivated by the application in \sref{s:BTD} we now begin our study of
the structure of symmetric $2$-plexes.  A \emph{cycle} of a $2$-plex
$P$ is a minimal non-empty partial Latin square $P'\subseteq P$ such
that each row and column appears in $P'$ either $0$ or $2$ times. The
\emph{length} of a cycle is half the number of entries that it
includes.  Necessarily, any $2$-plex $P$ is the union of cycles which
are pairwise disjoint on rows and columns.  
The cycle structure of symmetric $2$-plexes will be
important in our non-existence results, and to establish product
constructions and to determine fundamental properties that are useful
in computer searches.

We define a \emph{diagonal} to be a subset of a Latin square which
intersects each row and column exactly once. \emph{Partial diagonals}
are subsets of diagonals. A \emph{partial transversal of length
$\ell$} is a set of $\ell$ entries representing $\ell$ different rows,
columns and symbols.  So a partial transversal is \emph{not}
necessarily a subset of a transversal.

\begin{lemma}\label{l:symcyc}
Let $C$ be a cycle of a symmetric $2$-plex $P$ and let $S(C)$ be the
set of symbols that occur in $C$. Suppose that $C$ does not intersect
the main diagonal. Then either (a):
\begin{itemize}
\item[$\bullet$] each symbol from $S(C)$ occurs twice in $C$,
\item[$\bullet$] $|C|/2$ is odd, and 
\item[$\bullet$] $C$ is the union of two partial transversals, each of
  which is the transpose of the other,
\end{itemize} 
or (b):
\begin{itemize}
\item[$\bullet$] $C$ contains no repeated symbols,
\item[$\bullet$]  $C^T$ is also in $P$, 
\item[$\bullet$] $C\cup C^T$ is the union of two partial transversals, each of
  which is the transpose of the other, and
\item[$\bullet$] $C\cup C^T$ is also the union of two symmetric partial diagonals.
\end{itemize} 
 \label{lem:missthemain}
\end{lemma}

\begin{proof}
First assume that symbol $y_0$ occurs twice in $C$. 
Let $(x_0,x_1,y_0)\in C$. 
Since $P$ is symmetric and symbol $y_0$ occurs twice in $P$ (since $P$ is a $2$-plex), $(x_1,x_0,y_0)\in P$ and thus 
$(x_1,x_0,y_0)\in C$. 
Since $C$ avoids the main diagonal, 
$x_0\neq x_1$. 
Observe that there exists some $x_2\not\in\{x_0,x_1\}$ and $y_1\neq y_0$ such that 
$(x_1,x_2,y_1)\in C$. 
Then $(x_2,x_1,y_1)\in P$, but since
there are only $2$ symbols per column of $P$ we must have 
$(x_2,x_1,y_1)\in C$. 

Thus there exists a maximum $\ell\geq 1$, 
pairwise distinct  
$x_0,x_1,\dots,x_{2\ell}$ and
pairwise distinct 
$y_0,y_1,\dots,y_{2\ell-1}$ such that
for all $1\leq i\leq \ell$,
$$\big\{(x_{2i-1},x_{2i-2},y_{2i-2}),
(x_{2i-1},x_{2i},y_{2i-1}),
(x_{2i-2},x_{2i-1},y_{2i-2}),
(x_{2i},x_{2i-1},y_{2i-1})\big\}\subseteq C.$$
Observe that in each row and column $x_1,x_2,\dots,x_{2\ell-1}$ 
we have located two symbols.
Also, each symbol $y_0,y_1,\dots,y_{2\ell-1}$ occurs twice in
the entries we have identified. 
Now, column $x_{2\ell}$ must contain another symbol
$y_{2\ell}\not\in\{y_0,y_1,\dots,y_{2\ell-1}\}$. 
If $(x_0,x_{2\ell},y_{2\ell})\in C$,
then $(x_{2\ell},x_0,y_{2\ell})\in C$ and 
we are done. Also, 
$C$ partitions into the partial transversal 
$T=\{(x_i,x_{i+1},y_i): 0\leq i\leq 2\ell-1\}\cup\{(x_{2\ell},x_0,y_{2\ell})\}$
of odd length and its transpose. 
 
Otherwise, there exists
$x_{2\ell+1}\not\in\{x_0,x_1,\dots,x_{2\ell}\}$ where
$(x_{2\ell+1},x_{2\ell},y_{2\ell})$, $(x_{2\ell},x_{2\ell+1},y_{2\ell})\in C$.
In turn, there is 
$y_{2\ell+1}\not\in 
\{y_0,y_1,\dots,y_{2\ell}\}$ 
and $x_{2\ell+2}\not\in 
\{x_1,\dots,x_{2\ell+1}\}$
such that 
$(x_{2\ell+1},x_{2\ell+2},y_{2\ell+1})$, $(x_{2\ell+2},x_{2\ell+1},y_{2\ell+1})\in C$. 
If $x_{2\ell+2}=x_0$, then $C$ splits into two cycles, contradicting the fact that a cycle, by definition, must be minimal. 
Thus $x_{2\ell+2}\not\in\{x_0,x_1,\dots,x_{2\ell+1}\}$.
This contradicts the maximality of $\ell$. Thus Case (a) is complete. 
Case (b) is handled similarly. 
\end{proof} 
 
\begin{corollary}
If $P$ is a symmetric $2$-plex that does not intersect the main
diagonal, then $P$ is the union of $2$ transversals, one of which is
the transpose of the other.
\end{corollary}

\begin{corollary}\label{cor:atleasttwice}
Let $L$ be a Latin square with no transversals and let $P$ be a
symmetric $2$-plex in $L$. Then $P$ must intersect the main diagonal
at least twice.  In particular if $G$ is an abelian group whose Sylow
$2$-subgroups are cyclic and non-trivial and $L(G)$ has a partition into
symmetric $2$-plexes, then each such $2$-plex intersects the main
diagonal exactly twice.
\end{corollary}

An \emph{intercalate} is a $2\times 2$ Latin subsquare of a Latin square.

\begin{lemma}\label{l:D1D2}
Let $C$ be a cycle of a symmetric $2$-plex $P$ that intersects the
main diagonal.  Then 
\begin{itemize}
\item $C$ intersects the main diagonal exactly twice;
\item $C$ partitions into two partial diagonals $D_1(C)$ and $D_2(C)$, each
  of which is symmetric; 
\item $C$ contains a partial transversal of length $|C|/2-1$;
\item if $|C|>4$ or $C$ is an intercalate, $C$ does not contain a partial transversal of length $|C|/2$;
\item if $|C|=4$ and $C$ is not an intercalate, $C$ contains a partial transversal of length $2$ on the main diagonal.
\end{itemize} 
\end{lemma}

\begin{proof}	
  Let $y_0\in N(n)$ be a symbol in $C$ on the main diagonal.		
Then $(x_0,x_0,y_0)\in P$ for some $x_0\in N(n)$. Since $P$ is a symmetric $2$-plex, there is
$x_1\in N(n)$ such that $x_1\neq x_0$ and
$$\{(x_0,x_1,y_1),(x_1,x_0,y_1)\}\subseteq P$$
for some $y_1\in N(n)$ where $y_1\neq y_0$. 

Recursively, for some $k\geq 1$ there exist pairwise distinct  
$x_0,x_1,\dots,x_k$ and
pairwise distinct 
$y_0,y_1,\dots,y_k$ such that
$(x_0,x_0,y_0)\in P$ and $\{(x_i,x_{i-1},y_i),(x_{i-1},x_i,y_i)\}\subseteq P$
for all $1\leq i\leq k$.
By finiteness, choosing the maximum such $k\geq 1$, we must have 
$(x_k,x_k,y_{k+1})$ in $P$, for some $y_{k+1}$  
distinct from $y_1,\dots,y_k$. It is possible that $y_{k+1}=y_0$.  
Observe that:
$$\{(x_0,x_0,y_0),(x_k,x_k,y_{k+1})\}
\cup \{(x_i,x_{i-1},y_i),(x_{i-1},x_i,y_i): 1\leq i\leq k\}$$
is a cycle $C$ which contains the following partial transversal of length $k$: 
 $$\{(x_0,x_0,y_0),
(x_2,x_1,y_2),(x_3,x_2,y_3),
(x_4,x_3,y_4),\dots,
(x_k,x_{k-1},y_k)\}.$$
Also, observe that $C$ partitions into two symmetric partial
diagonals, based on the parity of $i$ in symbol $y_i$.

Finally, observe that within $C$, if we take a set of cells that includes
one symbol in each column and one symbol in each row, then we must
choose $y_1$ twice or not at all.  We can make a similar observation
for $y_2$ if $|C|>4$.  In particular, $C$ does not contain a partial
transversal of length $|C|/2=k+1$, except in the special case $|C|=4$ and
$y_0\neq y_2$.
\end{proof}

Now, consider a symmetric $2$-plex $P$ in a unipotent Latin square
$L$. Since each symbol occurs twice in a $2$-plex, exactly one cycle
$C$ in $P$ will intersect the main diagonal.  Furthermore, if $|C|=4$
it must be an intercalate. Thus from \lref{l:symcyc} and
\lref{l:D1D2}, we have the following corollary.

\begin{corollary}\label{cor:unipotnone}
If $P$ is a symmetric $2$-plex in a unipotent Latin square of order
$n$, then $P$ does not contain a transversal, but does contain a partial
transversal of length $n-1$. 
\end{corollary}

We are now ready to introduce the main non-existence result of
this paper.

\begin{theorem}\label{t:elemab}
  Let $G$ be the elementary abelian group of order $2^m$ where $m\geq2$.
  Then $L(G)$ does not contain a symmetric $2$-plex.
\end{theorem}

\begin{proof}
  Suppose that $P$ is a symmetric $2$-plex in $L(G)$.
  Observe that $L(G)$ is unipotent so \Cref{cor:unipotnone}
  provides a partial transversal $T$ of length $2^m-1$ in $P$.  In the
  notation of the proof of \lref{l:D1D2} we see that the row, column
  and symbol that are missing from $T$ are respectively $x_1$, $x_k$
  and $y_1$. As a consequence of \cite[Cor.\,6.6]{transurvey} we know
  that $T$ is contained within a transversal of $L(G)$, which means
  that $x_1+x_k=y_1$ in $G$. However, $(x_0,x_1,y_1)\in P$ implies
  that $x_1+x_0=y_1$. Hence $x_k=x_0$, which violates our choice of $x_k$,
  proving that $P$ cannot exist.
\end{proof}

Finally for this section, we define a symmetric $2$-plex to be
\emph{good} if and only if it partitions into two diagonals, each of
which is symmetric.  The good property will be needed for a product
construction in \sref{s:abelgrp}.
Combining \lref{l:symcyc} and \lref{l:D1D2}, we have the following. 

\begin{lemma}\label{lem:specialcycle}
A symmetric $2$-plex is good if and only if it does not contain a
cycle $C$ such that (i) $C$ avoids the main diagonal; and (ii) 
each symbol occurs an even number of times in $C$.
\end{lemma}

\section{Symmetric $2$-plex partitions of Cayley tables}\label{s:abelgrp}

In this section we solve various cases of \cref{cj:abelgrpcase}. 
That is, we  
partially answer the question of which Cayley
tables of abelian groups have partitions into symmetric $2$-plexes.
 We showed in \tref{t:elemab} that 
elementary abelian $2$-groups (other than $\Z_2$)
do not have partitions into symmetric
$2$-plexes (in fact they have no symmetric $2$-plexes at all). It can
also be checked by computer that $L({\Z_{n}})$ does not have a
partition into symmetric $2$-plexes when $n\in\{4,6,8\}$, although
there are symmetric $2$-plexes when $n\in\{6,8\}$.  We illustrate the
greatest possible number of disjoint symmetric $2$-plexes in these
cases:
\[
\begin{array}{cccccc}
\cellcolor{col1}0&\cellcolor{col1}1&2&3&4&5\\
\cellcolor{col1}1&\cellcolor{col1}2&3&4&5&0\\
2&3&\cellcolor{col1}4&\cellcolor{col1}5&0&1\\
3&4&\cellcolor{col1}5&\cellcolor{col1}0&1&2\\
4&5&0&1&\cellcolor{col1}2&\cellcolor{col1}3\\
5&0&1&2&\cellcolor{col1}3&\cellcolor{col1}4\\
\end{array}
\qquad\qquad
\begin{array}{cccccccc}
\cellcolor{col1}0&\cellcolor{col1}1&\cellcolor{col2}2&\cellcolor{col2}3&4&5&6&7\\
\cellcolor{col1}1&2&3&\cellcolor{col1}4&\cellcolor{col2}5&6&\cellcolor{col2}7&0\\
\cellcolor{col2}2&3&4&5&\cellcolor{col1}6&\cellcolor{col1}7&\cellcolor{col2}0&1\\
\cellcolor{col2}3&\cellcolor{col1}4&5&\cellcolor{col2}6&7&0&1&\cellcolor{col1}2\\
4&\cellcolor{col2}5&\cellcolor{col1}6&7&\cellcolor{col1}0&\cellcolor{col2}1&2&3\\
5&6&\cellcolor{col1}7&0&\cellcolor{col2}1&2&\cellcolor{col1}3&\cellcolor{col2}4\\
6&\cellcolor{col2}7&\cellcolor{col2}0&1&2&\cellcolor{col1}3&4&\cellcolor{col1}5\\
7&0&1&\cellcolor{col1}2&3&\cellcolor{col2}4&\cellcolor{col1}5&\cellcolor{col2}6\\
\end{array}
\]

\cref{cj:abelgrpcase} purports that the cases that we have ruled out
are the only ones where no partition is possible.

\subsection{Cyclic groups}

We start by considering \cref{cj:abelgrpcase} for cyclic groups. 
The following theorem utilises the skew starters studied in \sref{s:skew}.

\begin{theorem}\label{t:useskew}
If there exists a skew starter in $\Z_n$, then there exists a
partition of $L(\Z_{2n})$ into symmetric $2$-plexes.
\end{theorem}

\begin{proof}
Let $S=\{\{s_i,t_i\} : 1\leq i\leq (n-1)/2 \}$ be a skew starter.  We
construct a symmetric $2$-plex $P_0$ in $L(\Z_{2n})$ from which we
will build the symmetric $2$-plex partition.
Define $P_0:=Q_1\cup Q_2\cup Q_3\cup Q_4$ where
$$\begin{array}{c}
Q_1=\{(0,0,0)\}\cup 
\{(2s,2t,2(s+t)),(2t,2s,2(s+t)): \{s,t\}\in S \}; \\
Q_2=\{(2i,6i+1,8i+1): i\in \Z_n \}; \\
Q_3=\{(6i+1,2i,8i+1): i\in \Z_n \}; \\
Q_4=\{(n,n,0)\}\cup 
\{(n-2s,n-2t,2(n-s-t)),(n-2t,n-2s,2(n-s-t)): \{s,t\}\in S \}. 
\end{array}$$
Finally, $P_i=\{(a+2i,b+2i,c+4i):(a,b,c)\in P_0\}$, for each $0\leq i<n$. 
It is routine to check that $P_0,\dots,P_{n-1}$ partition $L(\Z_{2n})$ into
symmetric $2$-plexes.
\end{proof}

\tref{t:useskew} is no use for $\Z_{10}$ because there is no skew
starter in $\Z_5$. However, we can use a variant.

\begin{definition}\label{d:evenskew}
For $n\=2\bmod4$, we define an \emph{even skew starter} to be a set of
$n$ pairs $\{s_1,t_1\},\dots,\{s_{n},t_{n}\}$ of distinct elements
from $\Z_{n}$ such that
\begin{itemize}
\item[(i)] $\{s_1,t_1\}=\{0,n/2\}$.
\item[(ii)] The multiset $\{s_1,t_1\}\cup\dots\cup\{s_{n},t_{n}\}$
  covers each element from $\Z_{n}$ exactly twice.
\item[(iii)] The sums $s_2+t_2,s_3+t_3,\dots,s_{n}+t_{n}$ cover each
  non-zero element from $\Z_{n}$ exactly once.
\item[(iv)] If $\{x,y\}=\{s_i,t_i\}$ and $\{x',y'\}=\{s_j,t_j\}$ for
  $2\le i<j\le n$ and $x-y\=x'-y'\bmod n$ then $x\not\=x'\bmod2$.
\end{itemize}
\end{definition}

Part (iv) of this definition has important implications for the differences
$s_i-t_i$ amongst the pairs in our starter.  If $s_i-t_i\=n/2\=s_j-t_j$
for $2\le i<j$ then $s_i\not\=s_j\bmod2$ and $s_i\not\=t_j\bmod2$,
which implies that $s_j\=t_j\bmod2$, contradicting the requirement
that $s_j-t_j\=n/2\=1\bmod2$ (this is one reason why we limit our
definition to $n\=2\bmod4$).  For similar reasons we cannot have
$1<i<j<k$ such that $\pm(s_i-t_i)\=\pm(s_j-t_j)\=\pm(s_k-t_k)\bmod n$.
A counting argument then shows that for every difference 
$1\le d\le n/2$ there must be exactly two of the pairs $\{s_i,t_i\}$
for which $\pm(s_i-t_i)\=\pm d\bmod n$.

An example of an even skew starter in $\Z_{10}$ is
\begin{equation}\label{e:evsk10}
\{0,5\},\{0,2\},\{1,4\},\{1,8\},\{2,6\},\{3,4\},\{3,8\},\{5,9\},\{7,9\},\{6,7\}.
\end{equation}
Note that the differences mod 10 of these pairs are
$[\pm5,\pm2,\pm3,\pm3,\pm4,\pm1,\pm5,\pm4,\pm2,\pm1]$, covering all
differences twice.  The starter \eref{e:evsk10} allows us to find a
partition of $L(\Z_{10})$ into symmetric $2$-plexes via our next
result.

\begin{lemma}\label{l:evenskew}
If there exists an even skew starter in $\Z_n$ then $L(\Z_n)$ can be
partitioned into symmetric $2$-plexes.
\end{lemma}

\begin{proof}
  Suppose $\{s_1,t_1\},\dots,\{s_{n},t_{n}\}$ is an even skew starter in $\Z_n$.
  We define
  \[P_0=\big\{(0,0,0),(n/2,n/2,0)\big\}\cup\big\{(s_i,t_i,s_i+t_i),(t_i,s_i,s_i+t_i):2\le i\le n\big\}\]
  Parts (i)--(iii) of \dref{d:evenskew} ensure that $P_0$ is a symmetric
  $2$-plex in $L(\Z_n)$. Now for $1\le i<n/2$, define
  $P_i=\{(r+2i,c+2i,s+4i): (r,c,s)\in P_0\}$, where addition is
  performed in $\Z_n$. Each $P_i$ inherits the property of being a
  symmetric $2$-plex from $P_0$. If we can show that $P_i\cap P_j=\emptyset$
  for $0\le i<j<n/2$ then it will follow that $P_0,\dots,P_{n/2-1}$ partition
  $L(\Z_n)$. Suppose instead that $(r,c,s)\in P_i\cap P_j$. This is impossible
  if $r=c$, given that $0\not\=n/2\bmod2$. So there must be distinct
  $\{s_x,t_x\},\{s_y,t_y\}$ such that $s_x+2i\=r\=s_y+2j$ and
  $t_x+2i\=c\=t_y+2j\bmod n$. However, this means that
  $s_x-t_x\=r-c\=s_y-t_y\bmod n$ and $s_y-s_x\=2(i-j)\=0\bmod2$.
  This contradicts \dref{d:evenskew}(iv), and completes the proof.
\end{proof}

Even though our even skew starters are able to resolve some cases that
cannot be solved using skew starters, our next result shows that they
obey some of the same restrictions as skew starters. We only defined
an even skew starter in $\Z_{2n}$ when $n$ is odd (we have needed
this condition several times already).

\begin{lemma}\label{l:noevenstarter}
If there is an even skew starter in $\Z_{2m}$ then $m$ is coprime to $6$.
\end{lemma}

\begin{proof}
  Define $S=\sum_{i=1}^{m-1}i^2=m(m-1)(2m-1)/6$.  
  
  Suppose $\{\{s_i,t_i\}:1\le i\le2m\}$ is an even skew starter for $\Z_{2m}$.
  It is immediate from the definition that
  \begin{equation}\label{e:sumsq}
    \sum_{i=1}^{2m}(s_i+t_i)^2\=m^2+\sum_{j=1}^{2m-1}j^2\=2S\bmod m,
  \end{equation}
  and
  \begin{equation}\label{e:sqsum}
    \sum_{i=1}^{2m}(2s_i^2+2t_i^2)\=2\sum_{j=0}^{2m-1}2j^2\=8S\bmod m.
  \end{equation}
Subtracting \eref{e:sumsq} from \eref{e:sqsum} we find that
  \begin{equation}\label{e:diffsum}
    \sum_{i=1}^{2m}(s_i-t_i)^2\=6S\bmod m.
  \end{equation}
  However, above \eref{e:evsk10} we found that every difference mod
  $2m$ must be shared by exactly two of the pairs $\{s_i,t_i\}$, so
  \begin{equation}\label{e:diffsumb}
    \sum_{i=1}^{2m}(s_i-t_i)^2\=2\sum_{j=1}^{m-1}j^2=2S\bmod m.
  \end{equation}
  Comparison with \eref{e:diffsum} shows that $4S\=0\bmod m$. This is
  impossible if $m$ is divisible by $3$ because in that case
  $4S=2m(m-1)(2m-1)/3$ with $(m-1)(2m-1)\=1\bmod3$.
\end{proof}

It is an important caveat that \lref{l:noevenstarter} applies only to
cyclic groups. To illustrate this point we now give a partition of
$L(\Z_6\times\Z_3)$ into symmetric $2$-plexes. Our partition is
generated by a single base $2$-plex. For brevity, write the group
element $(x,y)$ as $xy$.  Then define a $2$-plex $P$ by taking the cells
(00,00), (30,30), (11,50), (30,32), (11,31), (31,50), (01,22),
(01,21), (21,22), (00,41), (32,41), (20,51), (12,40), (02,10),
(42,52), (02,51), (10,20), (12,42), (40,52) and their transposes.  The
nine 2-plexes in our partition are
$\{(r+t, c+t, s+2t):(r, c, s)\in P\}$ for $t\in\{(2i,j):i,j\in\Z_3\}$.

Next we give a construction for $\Z_{18}$. We know from
\lref{l:noevenstarter} that we cannot use a single base $2$-plex. Instead
we use three base $2$-plexes and shift by $6$ instead of $2$.

Let $P_0$ be the symmetric $2$-plex occupying the cells (0,0), (9,9), (8,12), (12,14), (3,11), (1,3), (2,8), (0,16), (4,15), (10,15), (2,9), (6,17), (6,7), (13,17), (1,16), (4,5), (7,14), (5,10), (11,13) and their transposes. Define $P_1$ and $P_2$ in a similar way from the cells (2,2), (11,11), (9,11), (0,8), (4,10), (3,7), (6,10), (1,14), (1,4), (7,12), (5,13), (13,14), (2,5), (15,16), (8,16), (6,15), (3,9), (0,17), (12,17) and
  (4,4), (13,13), (7,13), (5,9), (1,9), (2,15), (1,12), (7,16), (3,6), (0,3), (8,10), (2,17), (8,17), (6,16), (0,12), (4,11), (5,11), (10,14), (14,15), respectively. The nine 2-plexes of our partition of $L(\Z_{18})$ are
  $\{(r+6i,c+6i,s+12i):(r,c,s)\in P_j\}$ for
$i,j\in\{0,1,2\}$.

In an analogous way, we can find a partition of $L(\Z_{30})$ by defining
$P_0$ from cells (0,0), (15,15), (3,29), (10,28), (17,27), (21,29), (12,14), (8,26), (1,9), (18,28), (1,21), (12,16), (9,27), (8,23), (17,25), (4,14), (6,18), (10,23), (3,20), (6,19), (2,11), (4,13), (24,25), (5,16), (7,20), (15,24), (0,11), (2,5), (13,22), (7,22), (19,26);
$P_1$ from cells (2,2), (17,17), (15,17), (0,20), (0,8), (4,10), (7,19), (7,9), (6,22), (13,27), (23,29), (4,29), (14,16), (9,15), (16,21), (8,27), (2,13), (18,21), (23,26), (19,22), (14,28), (1,24), (3,24), (11,20), (6,12), (5,12), (3,10), (11,25), (1,28), (5,18), (25,26) and
$P_2$ from cells (4,4), (19,19), (14,18), (15,29), (7,13), (6,20), (2,28), (1,5), (2,10), (23,25), (7,17), (16,24), (0,28), (1,26), (16,17), (11,23), (5,6), (12,27), (4,11), (3,22), (0,19), (3,26), (15,20), (10,27), (13,18), (8,14), (8,9), (9,12), (21,22), (21,25), (24,29).
The 15 plexes of our partition are $\{(r+6i, c+6i, s+12i) : (r, c, s)\in P_j\}$ for $0\le i\le 4$ and $j\in\{0,1,2\}$.

We gave a partition of $L(\Z_{12})$ into symmetric $2$-plexes in \eref{e:Z12}.
Similar partitions for cyclic groups of order 16, 20, 24, 28 can be
found at \cite{WWWW}.

The following structural observations may be of use for the open
problem of determining when $L(\Z_{4n})$ partitions into symmetric
$2$-plexes.

\begin{lemma}\label{l:4sub}
  Suppose that $P$ is a $2$-plex in a Latin square $L$.
  If $L$ partitions into four Latin subsquares then each of those
  subsquares contains the same number of entries of $P$.
\end{lemma}

\begin{proof}
  Suppose $L$ partitions into four subsquares of order $m$ as follows:
  \[\left[
  \begin{array}{c|c}
    B_1&B_2\\\hline
    B_3&B_4\\
  \end{array}
  \right]
  \]
  Then $B_1$ and $B_4$ contain the same symbols. If $P$ contains $x$ entries
  in $B_1$ then $B_2$, $B_3$ and $B_4$ each contain $2m-x$ entries in order to
  have two entries of $P$ in each row, column and symbol respectively. Then
  to get $4m$ entries in $P$ overall, we must have $x=m=2m-x$.
\end{proof}

\begin{lemma}
  Let $P$ be any symmetric $2$-plex of $L(\Z_{4n})$.
  Partition $L(\Z_{4n})$ into $16$ subarrays according to the
  subgroup $H:=4\Z_{4n}$ and its cosets.  For each
  $i,j\in\Z_{4}$ let $x_{ij}$ be
  the number of entries from $P$ in the subarray with rows
  indexed by $H+i$ and columns indexed by $H+j$.
  Then $x_{02}=x_{20}=x_{13}=x_{31}$.
\end{lemma}

\begin{proof}
  Since $P$ is symmetric, $x_{ij}=x_{ji}$ for each
  $i$ and $j$. In particular, $x_{02}=x_{20}$ and $x_{13}=x_{31}$.  
  By \lref{l:4sub}, $x_{00}+x_{02}+x_{20}+x_{22}=2n$. Also
  $x_{00}+x_{22}+x_{13}+x_{31}=2n$ in order to get the correct
  number of symbols from $H$.  The result follows.
\end{proof}

\subsection{Product constructions}

In this subsection we give product constructions which will be useful
in the case when the Sylow $2$-subgroup of $G$ is non-cyclic.  We will
first need the following lemma.

\begin{lemma}\label{lem:theoddcase}
Let $G$ be an abelian group of odd order. Then $L(G)$ partitions into
$1$ symmetric transversal (being the main diagonal) and symmetric
$2$-plexes.	
\end{lemma}

\begin{proof}
For $g\in G$ let $T(g)=\{(i,i+g,2i+g):i\in G\}$. It is easy to see
that $T(g)$ is a transversal of $L(G)$ given that the map $i\mapsto2i$
is a bijection on $G$, because $G$ has odd order. When $g$ is the
identity element, $T(g)$ is the main diagonal. For non-identity elements
$g$ we pair $T(g)$ with $T(-g)$ to get a symmetric $2$-plex. Varying $g$
then gives us our required partition.
\end{proof}

\begin{lemma}\label{oddproduct}
Let $H$ be a subgroup of an abelian group $G$ such that (a)~$|H|$
is even; (b)~$|G/H|$ is odd; (c)~$L(H)$ has a partition into symmetric
$2$-plexes; and (d)~$L(H)$ has a partition into transversals.  Then
$L(G)$ has a partition into symmetric $2$-plexes.
\end{lemma}

\begin{proof}
  Let $n= |G/H|$.  Then we may consider $L(G)$ to be an $n\times n$
  array of blocks, each isotopic to $L(H)$ (two Latin squares are
  \emph{isotopic} if they are equivalent up to permutations of the
  rows and columns, and relabelling of the symbols). Let $H_{i,j}$ be
  the block in row $i$ and column $j$ of this array.  Since $|G/H|$ is
  odd, the main diagonal of $L(G/H)$ is a transversal. In turn, the
  blocks $H_{i,i}$ contain pairwise disjoint sets of symbols as $i$
  ranges across $0\leq i\leq n-1$.  Since $L(H)$ has a partition into
  symmetric $2$-plexes, so does $\bigcup_{i=0}^{n-1}H_{i,i}$.
 
Next, from \lref{lem:theoddcase}, the entries off the main
diagonal of $L(G/H)$ partition into symmetric $2$-plexes.  Suppose
that $P$ is one of these $2$-plexes. For two cells $(i,j)$ and $(j,i)$
occupied by $P$ we choose a transversal of $H_{i,j}$ and its transpose
in $H_{j,i}$. Doing this for all symmetric pairs of cells occupied by
$P$ gives us a symmetric $2$-plex in $L(G)$.  Since the squares
$H_{i,j}$ can be partitioned into transversals, we are able to repeat
the process for each of these transversals and for each choice of $P$
to obtain a decomposition of $L(G)$ into symmetric $2$-plexes.
\end{proof}

As examples of the previous lemma, $\Z_{2}\times\Z_{4}$ and
$\Z_{2}\times\Z_{6}$ satisfy the required conditions on $H$, as
shown by \tref{t:HP} and the following partitions:
\begin{equation}\label{e:Z2Z4-Z2Z6}
\begin{array}{cccccccc}
\cellcolor{col3}00&\cellcolor{col3}01&\cellcolor{col1}02&\cellcolor{col1}03&\cellcolor{col4}10&\cellcolor{col4}11&\cellcolor{col2}12&\cellcolor{col2}13\\
\cellcolor{col3}01&\cellcolor{col4}02&\cellcolor{col2}03&\cellcolor{col2}00&\cellcolor{col1}11&\cellcolor{col1}12&\cellcolor{col4}13&\cellcolor{col3}10\\
\cellcolor{col1}02&\cellcolor{col2}03&\cellcolor{col4}00&\cellcolor{col4}01&\cellcolor{col3}12&\cellcolor{col3}13&\cellcolor{col1}10&\cellcolor{col2}11\\
\cellcolor{col1}03&\cellcolor{col2}00&\cellcolor{col4}01&\cellcolor{col3}02&\cellcolor{col1}13&\cellcolor{col2}10&\cellcolor{col3}11&\cellcolor{col4}12\\
\cellcolor{col4}10&\cellcolor{col1}11&\cellcolor{col3}12&\cellcolor{col1}13&\cellcolor{col4}00&\cellcolor{col2}01&\cellcolor{col2}02&\cellcolor{col3}03\\
\cellcolor{col4}11&\cellcolor{col1}12&\cellcolor{col3}13&\cellcolor{col2}10&\cellcolor{col2}01&\cellcolor{col3}02&\cellcolor{col4}03&\cellcolor{col1}00\\
\cellcolor{col2}12&\cellcolor{col4}13&\cellcolor{col1}10&\cellcolor{col3}11&\cellcolor{col2}02&\cellcolor{col4}03&\cellcolor{col3}00&\cellcolor{col1}01\\
\cellcolor{col2}13&\cellcolor{col3}10&\cellcolor{col2}11&\cellcolor{col4}12&\cellcolor{col3}03&\cellcolor{col1}00&\cellcolor{col1}01&\cellcolor{col4}02\\
\end{array}
\qquad
\begin{array}{cccccccccccc}
\cellcolor{col5}00&\cellcolor{col1}01&\cellcolor{col1}02&\cellcolor{col4}03&\cellcolor{col3}04&\cellcolor{col6}05&\cellcolor{col2}10&\cellcolor{col3}11&\cellcolor{col2}12&\cellcolor{col4}13&\cellcolor{col5}14&\cellcolor{col6}15\\
\cellcolor{col1}01&\cellcolor{col5}02&\cellcolor{col5}03&\cellcolor{col1}04&\cellcolor{col4}05&\cellcolor{col2}00&\cellcolor{col6}11&\cellcolor{col4}12&\cellcolor{col2}13&\cellcolor{col6}14&\cellcolor{col3}15&\cellcolor{col3}10\\
\cellcolor{col1}02&\cellcolor{col5}03&\cellcolor{col6}04&\cellcolor{col2}05&\cellcolor{col4}00&\cellcolor{col6}01&\cellcolor{col1}12&\cellcolor{col3}13&\cellcolor{col3}14&\cellcolor{col5}15&\cellcolor{col4}10&\cellcolor{col2}11\\
\cellcolor{col4}03&\cellcolor{col1}04&\cellcolor{col2}05&\cellcolor{col6}00&\cellcolor{col3}01&\cellcolor{col3}02&\cellcolor{col6}13&\cellcolor{col2}14&\cellcolor{col1}15&\cellcolor{col5}10&\cellcolor{col4}11&\cellcolor{col5}12\\
\cellcolor{col3}04&\cellcolor{col4}05&\cellcolor{col4}00&\cellcolor{col3}01&\cellcolor{col5}02&\cellcolor{col2}03&\cellcolor{col1}14&\cellcolor{col2}15&\cellcolor{col6}10&\cellcolor{col1}11&\cellcolor{col6}12&\cellcolor{col5}13\\
\cellcolor{col6}05&\cellcolor{col2}00&\cellcolor{col6}01&\cellcolor{col3}02&\cellcolor{col2}03&\cellcolor{col5}04&\cellcolor{col4}15&\cellcolor{col1}10&\cellcolor{col5}11&\cellcolor{col3}12&\cellcolor{col1}13&\cellcolor{col4}14\\
\cellcolor{col2}10&\cellcolor{col6}11&\cellcolor{col1}12&\cellcolor{col6}13&\cellcolor{col1}14&\cellcolor{col4}15&\cellcolor{col5}00&\cellcolor{col5}01&\cellcolor{col4}02&\cellcolor{col3}03&\cellcolor{col2}04&\cellcolor{col3}05\\
\cellcolor{col3}11&\cellcolor{col4}12&\cellcolor{col3}13&\cellcolor{col2}14&\cellcolor{col2}15&\cellcolor{col1}10&\cellcolor{col5}01&\cellcolor{col6}02&\cellcolor{col6}03&\cellcolor{col4}04&\cellcolor{col5}05&\cellcolor{col1}00\\
\cellcolor{col2}12&\cellcolor{col2}13&\cellcolor{col3}14&\cellcolor{col1}15&\cellcolor{col6}10&\cellcolor{col5}11&\cellcolor{col4}02&\cellcolor{col6}03&\cellcolor{col5}04&\cellcolor{col1}05&\cellcolor{col3}00&\cellcolor{col4}01\\
\cellcolor{col4}13&\cellcolor{col6}14&\cellcolor{col5}15&\cellcolor{col5}10&\cellcolor{col1}11&\cellcolor{col3}12&\cellcolor{col3}03&\cellcolor{col4}04&\cellcolor{col1}05&\cellcolor{col6}00&\cellcolor{col2}01&\cellcolor{col2}02\\
\cellcolor{col5}14&\cellcolor{col3}15&\cellcolor{col4}10&\cellcolor{col4}11&\cellcolor{col6}12&\cellcolor{col1}13&\cellcolor{col2}04&\cellcolor{col5}05&\cellcolor{col3}00&\cellcolor{col2}01&\cellcolor{col6}02&\cellcolor{col1}03\\
\cellcolor{col6}15&\cellcolor{col3}10&\cellcolor{col2}11&\cellcolor{col5}12&\cellcolor{col5}13&\cellcolor{col4}14&\cellcolor{col3}05&\cellcolor{col1}00&\cellcolor{col4}01&\cellcolor{col2}02&\cellcolor{col1}03&\cellcolor{col6}04\\
\end{array}
\end{equation}
Thus for any abelian group $G$ of odd order,
$L(\Z_{2}\times\Z_{4}\times G)$ and $L(\Z_{2}\times \Z_{6}\times G)$
have partitions into symmetric $2$-plexes.

\begin{lemma}\label{l:doubling}
Let $G=H\times\Z_2$ be an abelian group such that (a)~$|H|$
is even; (b)~$L(H)$ has a partition into good symmetric
$2$-plexes; and (c)~$L(H)$ has a partition into transversals.  Then
$L(G)$ has a partition into good symmetric $2$-plexes.
\end{lemma}

\begin{proof}
Assume $H$ has order $2m$ and let $P_1$, $P_2,\dots,P_{m}$ be a set of
good symmetric $2$-plexes that partition $L(H)$. Let
$Q_1,Q'_1,Q_2,Q'_2,\dots, Q_m,Q'_m$ be a set of transversals that
partition $L(H)$.  For each $1\leq i\leq m$, by the definition of
\emph{good}, there exist disjoint symmetric partial Latin squares $D_i$ and
$D_i'$ such that $D_i\cup D_i'=P_i$ and each of $D_i$ and $D_i'$
intersects each row and column exactly once.  Next, consider $L(G)$ to
be a $2\times 2$ array of Latin squares, each isotopic to $L(H)$. For
each $1\leq i\leq m$, construct a symmetric $2$-plex $X_i$
($X_i'$) by taking $Q_i$ ($Q_i'$) from the top right quadrant,
$Q_i^T$ ($Q_i'^T$) from the bottom left quadrant, $D_i$ ($D_i'$) from
the top left quadrant and $D_i'$ ($D_i$) from the bottom right
quadrant.  

It can be observed that the symmetric $2$-plexes thus constructed
partition $L(G)$, and are also good.  To see the goodness property,
from $X_i$ take $D_i$ from the top left quadrant and $D_i'$ from the
bottom right quadrant to form one symmetric diagonal; with $Q_i$ from
the top right quadrant and $Q_i^T$ from the bottom left quadrant
forming the other diagonal.  The $2$-plex $X_i'$ can be similarly
partitioned based on quadrants.
\end{proof} 

We next show that $L(\Z_{2}\times \Z_{2p})$ has a partition into good
symmetric $2$-plexes for each $p\in \{2,3,5,7\}$. The cases of $p\in\{2,3\}$
are handled by the examples in \eref{e:Z2Z4-Z2Z6}, where the 2-plexes are
easily checked to be good. For $p\in\{5,7\}$ we give partitions that are
generated by two base $2$-plexes.

For $p=5$ let $P_0$ be the plex occupying 
the cells (00,00), (05,05), (14,14), (19,19), (15,17), (00,04), (11,15), (13,18), (16,17), (01,06), (06,09), (04,05), (02,12), (03,13), (02,10), (07,11), (08,12), (08,19), (01,10), (03,16), (07,18), (09,14) and their transposes. Let
$P_1$ occupy the cells (04,06), (14,18), (16,18), (01,05), (03,05), (11,12), (12,19), (16,19), (01,13), (09,17), (00,09), (03,10), (02,15), (02,17), (00,07), (04,11), (06,15), (07,13), (08,10), (08,14) and their transposes. The ten 2-plexes in our partition are
$\{(r+(0,2i), c+(0,2i), s+(0,4i)) : (r, c, s)\in P_j\}$ for
$0\le i\le 4$ and $j\in\{0,1\}$. These are easily checked to be good $2$-plexes,
given that $P_1$ contains a cycle of length 10.

For $p=7$ let
$P_0$ occupy the cells (00,00), (07,07), (12,12), (19,19),
(14,112), (01,05), (00,08), (111,113), (14,18), (06,09), (02,03),
(08,013), (03,06), (11,110), (10,113), (17,110), (011,13), (05,13),
(010,15), (013,18), (04,11), (012,15), (09,111), (07,16), (01,19),
(010,16), (04,17), (02,12), (011,112), (012,10), and their transposes.
Let $P_1$ occupy the cells
(16,18), (05,011), (00,04), (09,011), (19,113), (04,06), (13,19),
(15,110), (01,02), (03,08), (06,013), (10,17), (14,15), (11,112),
(010,111), (013,16), (09,113), (00,14), (012,13), (07,17), (07,110),
(03,18), (02,10), (05,11), (01,112), (08,12), (010,12), (012,111),
and their transposes.
The 14 plexes of our partition are
$\{(r+(0,2i), c+(0,2i), s+(0,4i)): (r,c,s) \in P_j\}$
for $0\le i\le 6$ and $j\in\{0,1\}$. Again, all these plexes are good
($P_1$ contains a cycle of length 14).

It is tempting in partitions like these to help us achieve the requirement
that each $2$-plex is good by ensuring that every $2$-plex hits the
main diagonal (cf.~\lref{lem:specialcycle}). However, this is in fact
impossible because of the next result.

\begin{theorem}\label{t:not2onmain}
For odd $m$, no symmetric $2$-plex in $L(\Z_2\times\Z_{2m})$ meets the main
diagonal in exactly $2$ cells.
\end{theorem}

\begin{proof}
  Let $P$ be a symmetric $2$-plex in $L(\Z_2\times\Z_{2m})$. Suppose
  that $P$ contains exactly two entries $e_1$ and $e_2$ on the main
  diagonal.  Since other entries occur in transpose pairs, we know
  that $e_1$ and $e_2$ must share the same symbol. So $e_1=(x,x,2x)$
  and $e_2=(x+i,x+i,2x)$ for some group elements $x,i$ where $i$ is an
  involution.  Let $H$ be the subgroup of
  $\Z_2\times\Z_{2m}$ generated by $(\alpha,1)$ where $\alpha$ is not the
  first coordinate of $i$. Since $m$ is odd, $H$ is an
  index-$2$ subgroup of $\Z_2\times\Z_{2m}$ that does not contain $i$.
  The cosets of $H$ partition $L(\Z_2\times\Z_{2m})$ into four
  subsquares of order $2m$.  By \lref{l:4sub},
  each of these subsquares contains exactly $2m$ entries from
  $P$. Since $2m$ is even, it also follows that each of these
  subsquares contains an even number of entries of $P$ on the main
  diagonal. However this contradicts our choice of $H$, because
  $e_1$ and $e_2$ will necessarily lie in different subsquares.
\end{proof}

Regarding \tref{t:not2onmain}, we note that the examples in \eref{e:Z2Z4-Z2Z6}
have $2$-plexes that hit the main diagonal 0, 4 or 6 times each.

\section{Concluding remarks}\label{s:conc}

In \sref{s:BTD}, we showed that an extended balanced tournament
design is equivalent to a partition of a (symmetric) Latin square into
symmetric $2$-plexes. With that motivation we considered which abelian
groups have a Cayley table that partitions into symmetric $2$-plexes.
We showed that elementary abelian $2$-groups (other than $\Z_2$) do not
have such a partition (\tref{t:elemab}).

If there is a skew starter in $\Z_m$ then we showed that $L(\Z_{2m})$
partitions into symmetric $2$-plexes (\tref{t:useskew}).  We also
showed (\tref{t:skewsummary}) that skew starters exist in $\Z_m$
whenever $m=5p>15$ for prime $p$ satisfying $p\=3\bmod4$ or
$p<100$. This helped us to show that Cayley tables of cyclic groups
of order $n=2m$ have a partition into symmetric $2$-plexes when
\begin{enumerate}
\item $n\=0\bmod4$ and $12\le n<32$, or
\item $n\=2\bmod4$ and $10\le n<42$, or
\item $42\le n\=2\bmod4$,
  except possibly when $n$ is divisible by $3$ or is
  equal to $10s$ for some $s$ that is the product of primes
  that are $1\bmod4$ and at least $100$.
\end{enumerate}

For non-cyclic abelian groups we showed there is a
partition of $L(\Z_2\times\Z_{2p})$ into symmetric $2$-plexes when
$p\in\{2,3,5,7\}$. We also found a partition of
$L(\Z_2\times\Z_3\times\Z_3)$. And we showed that we can under some
conditions add extra factors $\Z_2$ and still have a partition
(\lref{l:doubling}).

Our application to balanced tournament designs does not only apply to
Cayley tables. So it would be interesting to know about decompositions
into symmetric $2$-plexes for other symmetric Latin squares with nice
structure.  For example, the class of Steiner loops provides many
unipotent Latin squares that could yield (non-extended) balanced
tournament designs if they have suitable partitions.

It is also possible of course to consider partitions of Latin squares
into $k$-plexes for $k>2$.

\let\oldthebibliography=\thebibliography
\let\endoldthebibliography=\endthebibliography
\renewenvironment{thebibliography}[1]{%
	\begin{oldthebibliography}{#1}%
		\setlength{\parskip}{0.4ex plus 0.1ex minus 0.1ex}%
		\setlength{\itemsep}{0.4ex plus 0.1ex minus 0.1ex}%
	}%
	{%
	\end{oldthebibliography}%
}


\begin{thebibliography}{99}
		

\bibitem{BCCSZ}
J.\,N.~Bray, Q.~Cai, P.\,J.~Cameron, P.~Spiga and H.~Zhang,
The Hall-Paige conjecture, and synchronization for affine and diagonal groups,
\emph{J. Algebra} {\bf545} (2020), 27--42.
  
\bibitem{CGZ}
  K.~Chen, G.~Ge and L.~Zhu,  Starters and related codes,
  {\it J. Statist. Plann. Inference} {\bf86} (2000), 379--395.


\bibitem{CRC} 
  C.\,J.~Colbourn and J.\,H.~Dinitz (eds), ``Starters'', in:
  {\it Handbook of combinatorial designs} (2nd ed.),
  Chapman \& Hall/CRC, Boca Raton, 2007. 


\bibitem{Dav59} H.\,A. David,
  Tournaments and paired comparisons,
  {\it Biometrika} {\bf46} (1959), 139--149.
  
\bibitem{dWER} D.~de Werra,  T.~Ekim and C.~Raess,  Construction of sports schedules with multiple venues, {\it Disc. Appl. Math.} {\bf 154} (2006),  47--58.
  
  
  
\bibitem{EW11}
  J.~Egan and I.\,M.~Wanless, 
  Indivisible partitions of Latin squares,
  {\it J. Statist. Plann. Inference} {\bf141} (2011), 402--417.
  
        
\bibitem{evans} A.\,B.~Evans, The admissibility of sporadic simple groups, {\it J. Algebra} {\bf 321} (2009), 105--116.
	
\bibitem{GJ05} M.\,E.~Glickman and S.\,T.~Jensen, 
  Adaptive paired comparison design,
  {\it J. Statist. Plann. Inference} {\bf127} (2005), 279--293. 

\bibitem{LamkenStadium} 
  E.\,R.~Lamken, Stadium balanced arrays,
  {\it Bull. Inst. Combin. Appl.} {\bf 55} (2009), 9--16.


\bibitem{LV89} E.\,R.~Lamken and S.\,A.~Vanstone,
  Balanced tournament designs and related topics,
  {\it Discrete Math.} {\bf 77} (1989), 159--176.



 
	
\bibitem{WM} W.\,D.~Wallis and R.\,C.~Mullin,
  Recent advances in complementary and skew Room squares,
  {\it Congress. Numer.} {\bf 8} (1973), 521--532.
	

\bibitem{wilcox}
  S.~Wilcox,
  Reduction of the Hall-Paige conjecture to sporadic simple groups,
  {\it J. Algebra} {\bf321} (2009), 1407--1428.

\bibitem{Wan02}
  I.\,M.~Wanless, A generalisation of transversals for 
  Latin squares, {\it Electron.\ J.\ Combin.\/} {\bf9} (2002), R12.
  
\bibitem{transurvey}
  I.\,M.~Wanless,
  ``Transversals in Latin squares: A survey'', in
  R.~Chapman (ed.), {\it Surveys in Combinatorics 2011},
  London Math. Soc. Lecture Note Series {\bf392}, 
  Cambridge University Press, 2011, pp403--437.

\bibitem{WWWW} 
I.\,M.~Wanless, 
Author's homepage,\\
http://users.maths.monash.edu/\verb+~+iwanless/data/skewstarters.
  
\end{thebibliography}
\end{document}